\documentclass[11pt,reqno]{amsart}
\usepackage[T1]{fontenc}
\usepackage{lmodern}
\usepackage{amsmath,amssymb,enumerate}
\usepackage[margin=29mm,headheight=14pt]{geometry}
\usepackage{microtype}
\usepackage[unicode,hidelinks,bookmarksnumbered]{hyperref}
\hypersetup{
  pdftitle={Conformal welding is injective exactly at conformally removable Jordan curves},
  pdfauthor={Ren Hu and Hua Liu},
  pdfkeywords={conformal welding, conformal removability, Jordan curves, Cantor sets, Dirichlet energy, convex potentials}
}

\newtheorem{theorem}{Theorem}[section]
\newtheorem{lemma}[theorem]{Lemma}
\newtheorem{proposition}[theorem]{Proposition}
\newtheorem{corollary}[theorem]{Corollary}
\theoremstyle{definition}
\newtheorem{definition}[theorem]{Definition}
\theoremstyle{remark}
\newtheorem{remark}[theorem]{Remark}

\numberwithin{equation}{section}

\newcommand{\C}{\mathbb{C}}
\newcommand{\R}{\mathbb{R}}
\newcommand{\D}{\mathbb{D}}
\newcommand{\T}{\mathbb{T}}
\newcommand{\Sph}{\widehat{\mathbb{C}}}
\newcommand{\CH}{\mathrm{CH}}

\newcommand{\Stab}{\mathrm{Stab}}
\newcommand{\Aut}{\mathrm{Aut}}
\newcommand{\id}{\mathrm{id}}
\newcommand{\diam}{\operatorname{diam}}
\newcommand{\dist}{\operatorname{dist}}
\newcommand{\supp}{\operatorname{supp}}
\newcommand{\osc}{\operatorname{osc}}
\newcommand{\cof}{\operatorname{cof}}
\newcommand{\Div}{\operatorname{div}}
\newcommand{\Hau}{\mathcal{H}^1}
\newcommand{\Adm}{\mathcal{A}}
\newcommand{\M}{\mathcal{M}}
\newcommand{\Q}{\mathcal{Q}}
\newcommand{\loc}{\mathrm{loc}}
\newcommand{\TC}[1]{(\mathrm{T}_{#1})}

\title[Conformal welding and conformal removability]
  {Conformal welding is injective exactly at conformally removable Jordan curves}

\author[Ren Hu]{Ren Hu}
\address[Ren Hu]{School of Computing and Information Technology,
  Great Bay University, University Road No. 16, Dongguan 523000, China}
\address[Ren Hu]{Tsinghua Shenzhen International Graduate School,
  Tsinghua University, Xili University Town, Nanshan District,
  Shenzhen 518055, Guangdong, China}
\email{\href{mailto:renhu@gbu.edu.cn}{renhu@gbu.edu.cn}}

\author[Hua Liu]{Hua Liu}
\address[Hua Liu]{Department of Mathematics,
  Tianjin University of Technology \& Education, Tianjin 300222, P. R. China}
\email{\href{mailto:daliuhua@163.com}{daliuhua@163.com}}
\thanks{Hua Liu is the corresponding author.}

\date{}

\begin{document}

\begin{abstract}
We prove that the Jordan curves with a given realisable conformal welding form either one M\"obius class or continuum many. The first case occurs exactly for conformally removable curves. In the second case, one can obtain pairwise inequivalent curves by a Cantor family of homeomorphisms arbitrarily close to the identity. All these maps are conformal off a single totally disconnected compact subset of the original curve, which can be chosen in any neighbourhood of a point where a prescribed homeomorphism of the sphere, conformal off the original curve, fails to be conformal. The main step is local. If a homeomorphism is conformal off a Jordan arc of zero area and fails to be conformal at an interior point, then every compact subarc around that point is non-removable. We minimise a Dirichlet energy in two coordinate charts, imposing a zero-gradient condition on the image arc in the second chart. A convex potential detects the obstruction to constructing a global conformal map off the arc. Brouwer's fixed point theorem selects intervals on which to relax the constraint, and a finite-length estimate controls the energy loss. Finally, we analyse the stabiliser of the curve to distinguish the M\"obius classes of its images. A formal verification of the main results in Lean is also provided.
\end{abstract}

\maketitle

\section{Introduction}\label{sec:intro}

\subsection{The question}

Let $\Gamma\subset\Sph$ be a Jordan curve with complementary domains $\Omega$ and $\Omega^*$, and let $\Phi\colon\D\to\Omega$ and $\Psi\colon\D^*\to\Omega^*$ be conformal maps, where $\D$ is the unit disc and $\D^*=\Sph\setminus\overline{\D}$. By Carath\'eodory's theorem they extend to homeomorphisms of the closures, and
\[
h=\Psi^{-1}\circ\Phi\colon\T\to\T
\]
is an orientation preserving homeomorphism of the unit circle, the \emph{conformal welding} of $\Gamma$. It is determined for this labelling up to replacing $h$ by $B\circ h\circ A$ with $A\in\Aut(\D)$ and $B\in\Aut(\D^*)$. Transporting the labelling and the Riemann maps by a M\"obius map leaves $h$ unchanged. For unlabelled curves we say that two curves have the same welding if the labellings and Riemann maps can be chosen so that their boundary homeomorphisms agree, as in Lemma~\ref{lem:fibre}. The welding correspondence is neither surjective nor injective. See \cite{Bishop07}.

For a compact set $E\subset\Sph$ let $\CH(E)$ be the set of homeomorphisms of $\Sph$ that are conformal on $\Sph\setminus E$. The set $E$ is \emph{conformally removable}, or simply \emph{removable}, if every element of $\CH(E)$ is a M\"obius map. If two curves $\Gamma,\Gamma'$ have the same welding, then their Riemann maps glue to an element of $\CH(\Gamma)$ that maps $\Gamma$ onto $\Gamma'$. Hence a removable curve is determined by its welding up to M\"obius maps. The converse has been an open problem.

\medskip\noindent\textbf{Question.} \emph{Let $\Gamma$ be a Jordan curve that is not removable. Is there a Jordan curve with the same welding which is not a M\"obius image of $\Gamma$?} \medskip

Younsi \cite[Question~1.2]{Younsi18} and Bishop \cite[Question~6 in the author's version, p.~36]{BishopHard} ask this question. Bishop expects an affirmative answer. Rodriguez \cite[Conjecture~1.6]{Rodriguez} states an affirmative answer as a conjecture and traces it back to Lehto \cite{Lehto70}. At first sight the answer seems obvious: a non-removable curve $\Gamma$ admits a map $F\in\CH(\Gamma)$ that is not M\"obius, and $F(\Gamma)$ has the same welding as $\Gamma$. However, $F(\Gamma)$ may be a M\"obius image of $\Gamma$ although $F$ is not a M\"obius map. Younsi \cite[Theorem~1.3]{Younsi18} constructed a curve $\Gamma$ of zero area and a map $F\in\CH(\Gamma)$, not M\"obius, with $F(\Gamma)=\Gamma$. That the obvious argument is incomplete was first observed by Fortier Bourque \cite{FortierBourque}; see \cite{Younsi15,Younsi18} for the history.

The answer was known to be affirmative for two classes of curves. If $\Gamma$ has positive area, the measurable Riemann mapping theorem provides an infinite-dimensional family of elements of $\CH(\Gamma)$, and a dimension argument applies. According to \cite[Theorem~4.1]{Younsi18}, this case was first stated by Katznelson, Nag and Sullivan \cite{KNS}. Fortier Bourque \cite[Theorem~4.22]{FortierBourque} gives a detailed argument in the formulation for Jordan domains. If $\Gamma$ is a flexible curve, Rodriguez \cite[Corollary~1.4]{Rodriguez} finds for every $s\in[1,2]$ a map $F\in\CH(\Gamma)$ such that $F(\Gamma)$ has Hausdorff dimension $s$, so not all these images are M\"obius images of $\Gamma$; flexible curves are generic in the sense of Baire category. These results leave the general case of non-removable curves of zero area that are not flexible. See \cite[Question~5.23]{Younsi15} and \cite[Question~5.1]{Younsi18}.

\subsection{Results}

\begin{theorem}\label{thm:main}
Let $\Gamma\subset\Sph$ be a Jordan curve that is not conformally removable. Then there is $F\in\CH(\Gamma)$ such that $F(\Gamma)$ is not a M\"obius image of $\Gamma$. Consequently, a Jordan curve is determined by its conformal welding up to M\"obius maps if and only if it is conformally removable.
\end{theorem}

The main step is the following local result. By an \emph{embedding} we mean a homeomorphism onto the image.

\begin{theorem}\label{thm:local}
Let $A\subset\C$ be a Jordan arc of zero area, $p$ an interior point of $A$, $U\subset\C$ an open neighbourhood of $p$, and $F\colon U\to\C$ an embedding that is conformal on $U\setminus A$ and is not conformal in any neighbourhood of $p$. Then every compact subarc $K\subset A\cap U$ that contains $p$ in its relative interior is non-removable.
\end{theorem}

The hypothesis is purely local, while non-removability of $K$ means that there is a map of the whole sphere which is conformal off $K$ and is not M\"obius. Passing from the local map to a global one is the difficulty.

\begin{corollary}[Locality]\label{cor:local}
Let $A$ be a removable Jordan arc, $V\subset\Sph$ open, and $F\colon V\to\Sph$ an embedding that is conformal on $V\setminus A$. Then $F$ is conformal on $V$.
\end{corollary}

\begin{corollary}[Unions]\label{cor:union}
Let $E\subset\Sph$ be a Jordan arc or a Jordan curve that is the union of finitely many removable Jordan arcs, any two of which have only endpoints in common. Then $E$ is removable.
\end{corollary}

If $V$ contains $A$, Corollary~\ref{cor:local} is classical and holds for all removable compact sets; see \cite[p.~264]{JonesSmirnov} and \cite[Proposition~11]{Younsi16}. The point of the corollary is that $V$ need not contain $A$. For general compact sets this was left open in \cite{Younsi15,Younsi16}; Younsi \cite[Theorem~12]{Younsi16} proved it for quasicircles and for totally disconnected removable sets.

Whether the union of two intersecting removable compact sets is removable is a well-known question \cite{JonesSmirnov,Younsi15}, and for disjoint sets the answer is classical. Bishop \cite{BishopHard} notes that the question is open even for two Jordan arcs that share a single endpoint. Corollary~\ref{cor:union} answers it in this case. A conditional answer for all compact sets is discussed in Section~\ref{ss:recent}.

\begin{corollary}\label{cor:sub}
Let $\Gamma$ be a Jordan curve and let $F\in\CH(\Gamma)$ be not conformal in any neighbourhood of a point $p\in\Gamma$. Then every compact subarc of $\Gamma$ that contains $p$ in its relative interior is non-removable.
\end{corollary}

\subsection{Multiplicity and localisation}\label{ss:mult}

The \emph{welding fibre} of $\Gamma$ is the set of M\"obius classes of Jordan curves with the same welding as $\Gamma$. Bishop asks whether every such fibre is either a singleton or uncountable \cite[Question~8 in the author's version, p.~37]{BishopHard}. We determine its cardinality.

\begin{theorem}[Cardinality of the welding fibre]\label{thm:cardinality}
The welding fibre of a removable Jordan curve is a singleton. The welding fibre of every non-removable Jordan curve has cardinality $2^{\aleph_0}$.
\end{theorem}

For flexible curves the second conclusion already follows from the range of Hausdorff dimensions in \cite[Corollary~1.4]{Rodriguez}. We prove the general statement by counting normalised maps. We then show that the deformations can be localised on the original curve.

For a homeomorphism $F$ of $\Sph$ write $E(F)$ for the closed set of points at which $F$ is conformal in no neighbourhood. Thus $E(F)\subset\Gamma$ if $F\in\CH(\Gamma)$. We use uniform convergence in the spherical metric on the space of homeomorphisms. A Cantor set is a space homeomorphic to $\{0,1\}^{\mathbb N}$ with its product topology.

\begin{theorem}[Local Cantor families]\label{thm:cantor}
Let $\Gamma$ be a Jordan curve, let $F\in\CH(\Gamma)$ be non-M\"obius, and let $U\subset\Sph$ be open with $U\cap E(F)\ne\emptyset$. There exists a totally disconnected, non-removable compact set $L\subset E(F)\cap U$ such that every neighbourhood of the identity in $\CH(L)$ contains a Cantor set $\mathcal C$ for which the curves $G(\Gamma)$, $G\in\mathcal C$, have the same welding as $\Gamma$ and are pairwise M\"obius-inequivalent.
\end{theorem}

The same set $L$ works for every neighbourhood of the identity. Localisation means that $E(G)\subset L$ for all $G\in\mathcal C$. The maps may move points throughout $\Sph\setminus L$.

\subsection{Relation to recent work}\label{ss:recent}

Ntalampekos \cite{NtaCNED} has recently derived, among other results, that non-removable compact sets contain totally disconnected non-removable compact subsets (Theorem~1.6), that the union of two removable compact sets is removable (Theorem~1.7), and that Corollary~\ref{cor:local} holds with an arbitrary removable compact set in place of $A$ (Theorem~1.8). For these consequences he assumes results on circle domains announced in the preprints \cite{OAIKoebe,OAIRemovable}. Under these assumptions, Theorem~1.8 of \cite{NtaCNED} also implies Theorem~\ref{thm:local} and Corollary~\ref{cor:sub}. Indeed, if the specified subarc were removable, one could apply locality in a neighbourhood of $p$ meeting the original arc or curve only in that subarc. Together with Section~\ref{sec:global}, this would give Theorem~\ref{thm:main}. In the setting of Theorem~\ref{thm:cantor}, choose a disc $B$ meeting $E(F)$ with $\overline B\subset U$. Theorem~1.8 of \cite{NtaCNED} would imply that $E(F)\cap\overline B$ is non-removable, by applying locality on $B$ in planar coordinates. Theorem~1.6 of \cite{NtaCNED} would then give a totally disconnected non-removable compact subset of $E(F)\cap U$.

Our proof for arcs uses only classical results and is independent of these preprints. The requirement that a function remain Sobolev in a second coordinate system with vanishing gradient on an exceptional set also occurs in \cite{OAIRemovable}. Here we fix both charts and vary the subarcs on which we impose the requirement. In the zero-area arc case we obtain the set $L$ directly by varying the constrained subarcs in the iteration. The passage from $L$ to a Cantor family uses the countability of the stabiliser and a category argument of Mycielski \cite{Mycielski}.

\subsection{Outline of the proof}\label{ss:outline}

Let $F$, $A$, $K$ be as in Theorem~\ref{thm:local} and $G=F^{-1}$.

\smallskip\noindent \emph{A Dirichlet problem in two charts (Section~\ref{sec:var}).} We minimise $\int_\C|D(H-\id)|^2$ among continuous maps $H\colon\C\to\R^2$ such that $H$ is locally Sobolev and $H\circ G$ is locally Sobolev near the image of the relative interior of $K$, with $D(H\circ G)=0$ almost everywhere on that image. If the identity were admissible, $G$ would satisfy the Cauchy-Riemann equations almost everywhere near $F(p)$ and would be conformal there by Weyl's lemma. So the minimal energy is positive when $F$ is not conformal at $p$.

\smallskip\noindent \emph{The convex potential (Sections~\ref{sec:top} and~\ref{sec:pot}).} The minimiser $H$ is harmonic off $K$, has positive Jacobian there, and has connected fibres. The target condition is stable under Lipschitz composition. Since $H$ is proper, each $\varphi\circ H$ with $\varphi\in C_c^\infty(\R^2)$ is a compactly supported admissible variation. Testing the Euler-Lagrange equations with these variations shows that the measure $H_*(DH\,DH^{T}dA)$ is divergence free in the plane of values. In the plane this produces a convex function $P$ whose Hessian is the cofactor of this measure. The map
\[
f=\tfrac12\bigl(H+\nabla P\circ H\bigr)
\]
is conformal off $K$ and injective there. If $P$ is differentiable, $f$ is a homeomorphism of $\Sph$, conformal off $K$ and not M\"obius, and we are done. The obstruction consists of the points $H(p)$, $p\in K$, at which the subdifferential of $P$ is not a single point.

\smallskip\noindent \emph{Relaxation chosen by the solution (Sections~\ref{sec:rec}-\ref{sec:main}).} If the second Sobolev condition is dropped near a point $p\in K$, then $H$ becomes harmonic at $p$ and the subdifferential at $H(p)$ is a point. We drop the condition on small intervals, and we want every subdifferential of the \emph{new} solution to have diameter less than $\epsilon$, while the energy decreases by less than $\eta$. We let the lengths of the intervals be continuous functions of the solution and apply Brouwer's theorem: at a fixed point an interval is present only if a nearby solution has a subdifferential of diameter at least $\epsilon$ over the corresponding part of $K$. As the mesh tends to zero, the intervals accumulate on a compact set $S\subset K$, and every point of $H_*(S)$, where $H_*$ is the limit map, is a point at which a limiting convex function has a subdifferential of diameter at least $\epsilon$. Within the compact set $H_*(K)$ these points form a set of finite length. Since only countably many fibres of $H_*$ are non-degenerate, almost all level sets of its coordinates on $S$ are finite. This implies that $H_*$ satisfies the second Sobolev condition across $S$ as well. So $H_*$ is a competitor for the original problem and no energy is lost in the limit.

\smallskip\noindent \emph{Iteration (Section~\ref{sec:iter}).} We iterate with $\epsilon=2^{-k}$ and with energy losses so small that the bounds already obtained persist in the limit.

\smallskip\noindent \emph{From local to global (Section~\ref{sec:global}).} If $\Gamma$ is non-removable, then by Corollary~\ref{cor:sub} it contains non-removable subarcs of arbitrarily small diameter, and hence there are elements of $\CH(\Gamma)$ arbitrarily close to the identity that are not M\"obius maps. If $F(\Gamma)$ were a M\"obius image of $\Gamma$ for all $F\in\CH(\Gamma)$, a Baire category argument would show that the stabiliser of $\Gamma$ in $\CH(\Gamma)$ is uncountable. Then it contains a one-parameter group, the welding of $\Gamma$ is quasisymmetric, and $\Gamma$ is a quasicircle, which is removable.

\smallskip\noindent \emph{Multiplicity (Section~\ref{sec:mult}).} Applying the small-deformation argument to each image of $\Gamma$ shows that the space of normalised maps has no isolated points. Each M\"obius class accounts for at most countably many of these maps. To localise the construction, we remove a neighbourhood of each centre of a successively finer grid before applying Proposition~\ref{prop:main} at each step. The possible singularities then lie in a totally disconnected compact set. A Cantor construction separates the image classes simultaneously.

\subsection{Conventions and classical facts}\label{ss:conv}

``Conformal'' means holomorphic and injective. M\"obius maps are orientation preserving. $B(z,r)$ is an open disc, $|E|$ is the Lebesgue measure of $E$ (planar or linear), $\Hau$ is the one-dimensional Hausdorff measure, $D$ is the derivative, and $dA$ the area measure. For a $2\times2$ matrix,
\[
\cof\begin{pmatrix}a&b\\c&d\end{pmatrix}=\begin{pmatrix}d&-c\\-b&a\end{pmatrix},
\qquad (\cof B)^{T}B=(\det B)\,I .
\]
$C$ denotes constants that may change from line to line.

We use the following classical facts: the characterisation of $W^{1,2}_{\loc}$ by absolute continuity on lines (ACL) and the chain rule for Lipschitz functions \cite{Ziemer}; the Courant-Lebesgue lemma; Weyl's lemma; Brouwer's fixed point theorem and the Brouwer degree \cite{FonsecaGangbo}; Vitali's covering lemma; the subdifferential $\partial P$ of a finite convex function $P$ on $\R^2$ is non-empty, compact, locally bounded and has closed graph, and $P$ is $C^1$ if $\partial P$ is everywhere a single point \cite{Rockafellar}; the area theorem, Carath\'eodory's theorem on the boundary behaviour of Riemann maps and Schwarz reflection \cite{Pommerenke}; the complement in $\Sph$ of a Jordan arc is connected and simply connected; the measurable Riemann mapping theorem, the Beurling-Ahlfors extension theorem and the removability of quasicircles \cite{LehtoVirtanen}; closed subgroups of Lie groups are Lie subgroups; the Baire category theorem and elementary facts on Polish spaces \cite{Kechris}.

\begin{lemma}\label{lem:elem}
\begin{enumerate}[(a)]
\item A compact subset of a removable set is removable.
\item A removable compact set has zero area.
\end{enumerate}
\end{lemma}

\begin{proof}
(a) $E'\subset E$ implies $\CH(E')\subset\CH(E)$. (b) If $|E|>0$, the normalised solution of the Beltrami equation with coefficient $\frac12\mathbf 1_E$ is a homeomorphism of $\Sph$ which is conformal off $E$ and is not M\"obius.
\end{proof}

\section{A Dirichlet problem in two charts}\label{sec:var}

Throughout Sections~\ref{sec:var}-\ref{sec:iter} the data $A,p,U,F,K$ of Theorem~\ref{thm:local} are fixed, except that we do not assume that $F$ is not conformal near $p$ until it is needed. We write
\[
G=F^{-1}\colon F(U)\to U,\qquad K=\gamma([0,1]),\quad \gamma\colon[0,1]\to K\ \text{a homeomorphism}.
\]
We have $|K|=0$. The set $F(K)$ is allowed to have positive area. Note that $\gamma((0,1))$ is relatively open in $A$.

\subsection{The target condition}

Let $\mathcal O$ be the family of open subsets of $(0,1)$ with finitely many components, including the empty set.

\begin{definition}\label{def:TC}
Let $O\in\mathcal O$. A continuous function $u\in W^{1,2}_{\loc}(\C)$ satisfies the \emph{target condition} at a point $q\in F(K)$ if there is a neighbourhood $W\subset F(U)$ of $q$ with
\[
u\circ G\in W^{1,2}(W)\qquad\text{and}\qquad D(u\circ G)=0\ \text{a.e. on }W\cap F(K).
\]
It satisfies $\TC{O}$ if it satisfies the target condition at every point of $F(\gamma(O))$.
\end{definition}

If $|F(K)|=0$, the requirement on $F(K)$ is void. Since $G$ is conformal off $F(A\cap U)$, $\TC{O}$ implies
\begin{equation}\label{eq:energy}
\int_W|D(u\circ G)|^2\,dA=\int_{G(W)}|Du|^2\,dA
\end{equation}
for every open $W\subset F(U)$ with $W\cap F(A\cap U)\subset F(\gamma(O))$: off $F(K)$ this is the change of variables formula, $D(u\circ G)=0$ a.e. on $W\cap F(K)$, and $|K|=0$. By covering a compact set with finitely many neighbourhoods we see that $u\circ G\in W^{1,2}(W)$ for every rectangle $W$ with $\overline W\subset F(U)$ compact and $\overline W\cap F(A\cap U)\subset F(\gamma(O))$. So $W$ can be chosen independently of $u$. We call such $W$ an \emph{admissible rectangle for $O$}; every point of $F(\gamma(O))$ has arbitrarily small admissible rectangles as neighbourhoods.

\begin{lemma}\label{lem:stable}
\begin{enumerate}[(a)]
\item If $u_1,\dots,u_m$ satisfy $\TC{O}$ and $\Lambda\colon\R^m\to\R$ is Lipschitz, then $\Lambda(u_1,\dots,u_m)$ satisfies $\TC{O}$. In particular $\TC{O}$ is a linear condition.
\item Let $u$ satisfy $\TC{O}$, let $\Omega$ be a bounded open set and $k\in\R$ with $u<k$ on $\partial\Omega$. Then $v=(u-k)_+\mathbf 1_\Omega$ satisfies $\TC{O}$, has compact support in $\Omega$, and $Dv=\mathbf 1_{\Omega\cap\{u>k\}}Du$ a.e.
\item If $u\in W^{1,2}_{\loc}(\C)$ is continuous and constant in a neighbourhood of a point $\gamma(s)$, it satisfies the target condition at $F(\gamma(s))$.
\end{enumerate}
\end{lemma}

\begin{proof}
(a) The ACL characterisation gives the estimate
\[
|D(\Lambda(u_1,\dots,u_m))|\le\operatorname{Lip}(\Lambda)\Bigl(\sum_i|Du_i|^2\Bigr)^{1/2}
\quad\text{a.e.}
\]
It applies also to $u_1\circ G,\dots,u_m\circ G$, whose gradients vanish almost everywhere on the constrained part of $F(K)$. For (b) note that $v$ vanishes in a neighbourhood of $\partial\Omega$. So near each point $v$ is equal to $(u-k)_+$ or to $0$. (c) is trivial.
\end{proof}

\subsection{The minimiser}

Let $x_1,x_2$ be the coordinates of $\C=\R^2$. For $O\in\mathcal O$ and $i=1,2$ let $\Adm^i_O$ be the set of continuous $h\in W^{1,2}_{\loc}(\C)$ which satisfy $\TC{O}$ and $D(h-x_i)\in L^2(\C)$. Fix $\chi\in C_c^\infty(\C)$ with $\chi=1$ near $K$. Then $(1-\chi)x_i\in\Adm^i_O$ for all $O$. Put
\begin{equation}\label{eq:mstar}
m_*=\sum_{i=1,2}\int_\C|D(\chi x_i)|^2\,dA .
\end{equation}

\begin{lemma}\label{lem:min}
The functional $h\mapsto\int_\C|D(h-x_i)|^2dA$ attains its minimum on $\Adm^i_O$ at a function $h_i$, which is unique up to an additive constant. For every continuous $v\in W^{1,2}_{\loc}(\C)$ which satisfies $\TC{O}$,
\begin{align}
&\int_\C D(h_i-x_i)\cdot Dv\,dA=0\qquad\text{if }Dv\in L^2(\C),\label{eq:EL1}\\
&\int_\C Dh_i\cdot Dv\,dA=0\qquad\text{if $v$ has compact support.}\label{eq:EL2}
\end{align}
\end{lemma}

\begin{proof}
\emph{Step 1: a limit in energy.} Let $a$ be the infimum and $h^n\in\Adm^i_O$ a minimising sequence. Since $\frac12(h^n+h^m)\in\Adm_O^i$, the parallelogram identity gives $\|D(h^n-h^m)\|_2^2\le2\|D(h^n-x_i)\|_2^2+2\|D(h^m-x_i)\|_2^2-4a\to0$. After adding constants, $h^n\to h$ in $W^{1,2}_{\loc}(\C)$ and $D(h^n-x_i)\to D(h-x_i)$ in $L^2$. For $v$ as in \eqref{eq:EL1} and $s\in\R$ we have $\|D(h^n-x_i)+sDv\|_2^2\ge a$. Letting $n\to\infty$ and using $\|D(h-x_i)\|_2^2=a$ we obtain \eqref{eq:EL1} for $h$. If $v$ has compact support, $\int Dx_i\cdot Dv=0$, and \eqref{eq:EL2} follows. This does not use that $h$ is continuous or satisfies $\TC{O}$.

\emph{Step 2: $h$ has a continuous representative.} Fix $z\in\C$. By Fubini's theorem and the one-dimensional Sobolev embedding, after passing to a subsequence, $h^n\to h$ uniformly on $\partial B(z,r)$ for a.e. $r>0$, where $h$ has an absolutely continuous trace. Let $r$ be such a radius, $k>\max_{\partial B(z,r)}h$ and $v_n=(h^n-k)_+\mathbf 1_{B(z,r)}$. For large $n$, $v_n$ is an admissible test function by Lemma~\ref{lem:stable}(b), and $Dv_n\to\mathbf 1_{B(z,r)}D(h-k)_+$ in $L^2$, because truncation is continuous in $W^{1,2}$. So \eqref{eq:EL2} gives $\int_{B(z,r)}|D(h-k)_+|^2=0$, and hence $h\le k$ a.e. in $B(z,r)$. The same argument applies to minima. So for a.e. $r$ the essential oscillation of $h$ on $B(z,r)$ is at most $\osc_{\partial B(z,r)}h\le\int_{\partial B(z,r)}|Dh|$. Squaring, using the Cauchy-Schwarz inequality and integrating with respect to $dr/r$ we obtain for $0<\rho<R$
\begin{equation}\label{eq:osc}
\bigl(\osc_{B(z,\rho)}h\bigr)^2\,\log\frac R\rho\le2\pi\int_{B(z,R)}|Dh|^2\,dA ,
\end{equation}
where $\osc$ is the essential oscillation. So $h$ has a continuous representative, which we use from now on.

\emph{Step 3: $h$ satisfies $\TC{O}$.} Let $W$ be an admissible rectangle for $O$. By \eqref{eq:energy} applied to $h^n-h^m$, $D(h^n\circ G)$ is a Cauchy sequence in $L^2(W)$. Moreover $h^n\circ G$ converges in $L^2$ on a disc $B\subset W$ whose closure does not meet $F(A\cap U)$. By Poincar\'e's inequality $h^n\circ G\to g$ in $W^{1,2}(W)$, and $Dg=0$ a.e. on $W\cap F(K)$. We show that $g=h\circ G$ a.e.; this is clear off $F(K)$, but $F(K)$ may have positive area. For a.e. horizontal line $l$, a subsequence of $h^n\circ G$ converges uniformly on $l\cap W$ to a continuous function $g_l$ that agrees with $g$ a.e. on $l\cap W$ and, for a.e. such $l$, with $h\circ G$ a.e. on $(l\cap W)\setminus F(K)$. By continuity $g_l=h\circ G$ on the relatively open set $(l\cap W)\setminus F(K)$. This set is dense in $l\cap W$ for all but countably many $l$: otherwise $l$ contains a non-degenerate segment of the Jordan arc $F(K)$, segments on different lines are disjoint subarcs of $F(K)$, and an arc contains at most countably many disjoint non-degenerate subarcs. Hence $g_l=h\circ G$ on $l\cap W$ for a.e. $l$, and $g=h\circ G$ a.e. in $W$.

So $h\in\Adm_O^i$ is a minimiser. Uniqueness follows from strict convexity of the norm.
\end{proof}

Fix $R_0$ with $K\cup\supp\chi\subset B(0,R_0)$. For $|z|>R_0$ the function $h_i-x_i$ is harmonic by \eqref{eq:EL2}. Since it has finite energy, its Laurent expansion contains no logarithm and no growing terms, and it has a limit at $\infty$. We normalise $h_i$ so that this limit is $0$, and put
\[
H_O=(h_1,h_2)\colon\C\to\R^2=\C,\qquad m(O)=\int_\C|D(H_O-\id)|^2\,dA .
\]
Then $m(O)\le m_*$, and the Laurent expansion gives a constant $C_0$ depending only on $R_0$ and $m_*$ with
\begin{equation}\label{eq:infty}
|H_O(z)-z|\le\frac{C_0}{|z|},\qquad|D(H_O-\id)(z)|\le\frac{C_0}{|z|^2}\qquad(|z|\ge2R_0).
\end{equation}

\begin{lemma}\label{lem:pyth}
If $O',O\in\mathcal O$ and $O'\subset O$, then $m(O')\le m(O)$ and
\[
\|D(H_O-H_{O'})\|_2^2=m(O)-m(O').
\]
\end{lemma}

\begin{proof}
We have $\Adm^i_O\subset\Adm^i_{O'}$, so the components of $H_O-H_{O'}$ satisfy $\TC{O'}$, and \eqref{eq:EL1} for $O'$ gives $\int D(H_{O'}-\id)\cdot D(H_O-H_{O'})=0$. Expand $\|D(H_O-\id)\|_2^2$.
\end{proof}

\begin{lemma}\label{lem:pos}
If $F$ is not conformal in any neighbourhood of the point $p$ in the relative interior of $K$, then $m((0,1))>0$.
\end{lemma}

\begin{proof}
If $m((0,1))=0$, then $H_{(0,1)}=\id$ by the normalisation, so both coordinates satisfy the target condition at $F(p)$. Hence $G\in W^{1,2}(W)$ for a neighbourhood $W$ of $F(p)$, $G$ is holomorphic in $W\setminus F(K)$ and $DG=0$ a.e. on $W\cap F(K)$. So $\bar\partial G=0$ a.e. in $W$, and $G$ is holomorphic in $W$ by Weyl's lemma. Being injective, it is conformal, and so $F$ is conformal near $p$.
\end{proof}

\section{Topological properties of the minimisers and their limits}\label{sec:top}

The properties in this section are needed for minimisers and also for weak limits of minimisers. We therefore introduce a class of maps that is closed under such limits.

\begin{definition}\label{def:M}
$\M$ is the set of continuous maps $H\in W^{1,2}_{\loc}(\C;\R^2)$ with $\|D(H-\id)\|_2^2\le m_*$ which are harmonic on $\C\setminus K$, satisfy \eqref{eq:infty} with $H$ in place of $H_O$, and are such that for every $e\in\R^2\setminus\{0\}$ and every bounded open set $\Omega$
\begin{equation}\label{eq:max}
\max_{\overline\Omega}e\cdot H=\max_{\partial\Omega}e\cdot H .
\end{equation}
\end{definition}

Replacing $e$ by $-e$ we also have the minimum principle. As in Step~2 of the proof of Lemma~\ref{lem:min}, \eqref{eq:max} implies \eqref{eq:osc} for $h=e\cdot H$, $H\in\M$.

\begin{lemma}\label{lem:compact}
$H_O\in\M$ for all $O\in\mathcal O$. Every sequence in $\M$ has a subsequence $H_n$ that converges locally uniformly to some $H\in\M$, with $D(H_n-\id)\rightharpoonup D(H-\id)$ weakly in $L^2(\C)$.
\end{lemma}

\begin{proof}
Test functions supported off $K$ show that $H_O$ is harmonic there. Suppose that $\sup_\Omega e\cdot H_O>k>\max_{\partial\Omega}e\cdot H_O$. The function $v=(e\cdot H_O-k)_+\mathbf 1_\Omega$ is an admissible test function by Lemma~\ref{lem:stable}. Taking the combination of \eqref{eq:EL2} for $i=1,2$ with coefficients $e_1,e_2$ we get $\int|Dv|^2=0$, so $v=0$, a contradiction. Hence $H_O\in\M$.

For $H\in\M$ the integrals $\int_{B(0,R)}|DH|^2$ are bounded in terms of $R$ and $m_*$. So \eqref{eq:osc} gives local equicontinuity, and \eqref{eq:infty} with \eqref{eq:max} gives local boundedness. The compactness statement follows from the theorem of Arzel\`a-Ascoli, and all conditions in Definition~\ref{def:M} are preserved in the limit.
\end{proof}

\begin{lemma}\label{lem:top}
Let $H\in\M$.
\begin{enumerate}[(i)]
\item If $z\in\C\setminus K$, or if $z\in K$ and $H$ is harmonic in a neighbourhood of $z$, then $\det DH(z)>0$.
\item $|H(K)|=0$.
\item All fibres $H^{-1}(r)$, $r\in\C$, are non-empty and connected. If $z$ is as in (i), then $H^{-1}(H(z))=\{z\}$. A fibre with more than one point is a subarc of $K$, and there are at most countably many such fibres.
\end{enumerate}
\end{lemma}

\begin{proof}
(i) Let $e\in\R^2$ be a unit vector, $h=e\cdot H$ and $t\in\R$. By \eqref{eq:max} no component of $\{h>t\}$ is bounded. By \eqref{eq:infty}, on the circle $|z|=r$ the function $h$ and its angular derivative differ from those of $e\cdot z$ by $O(1/r)$. Hence there is $R=R(t)$ such that for $r>R$ the set $\{h>t\}\cap\{|z|=r\}$ is an open arc containing $re$. These arcs are joined by the ray $\{re:r>R\}$. As every component of $\{h>t\}$ is unbounded and so meets $\{|z|=r\}$ for all large $r$, there is only one component. So $\{h>t\}$ is connected, and likewise $\{h<t\}$.

Suppose that $z$ is as in (i), $Dh(z)=0$, and let $t=h(z)$. The function $h$ is not constant near $z$, since otherwise it would be constant on the connected set $\C\setminus K$, contradicting \eqref{eq:infty}. So near $z$ the set $\{h\neq t\}$ consists of $2m\ge4$ sectors on which $h-t$ is alternately positive and negative. Two different positive sectors can be joined by a simple path in $\{h>t\}$. The path has positive distance from $z$. After trimming, it can be completed by two short arcs in the two sectors ending at $z$ to a Jordan curve $J\subset\{h>t\}\cup\{z\}$, which separates two of the negative sectors near $z$. This contradicts the connectedness of $\{h<t\}$. So $Dh(z)\ne0$ for every $e$, that is, $\det DH(z)\neq0$. On the connected set $\C\setminus K$ the determinant has constant sign and tends to $1$ at $\infty$; it is therefore positive. As $\C\setminus K$ is dense, it is positive also at the points $z\in K$ in question.

(ii) For $\delta>0$ let $Q$ run through the squares of side $\delta$ of a grid which meet $K$. By \eqref{eq:osc} for the two coordinates, $(\diam H(Q))^2\le C\int_{Q^*}|DH|^2$, where $Q^*$ is a concentric disc of radius $C\delta$. The discs $Q^*$ have bounded overlap, so
\[
|H(K)|\le C\int_{\{z:\dist(z,K)<C\delta\}}|DH|^2\,dA\longrightarrow C\int_K|DH|^2\,dA=0\qquad(\delta\to0).
\]

(iii) By \eqref{eq:infty}, $H$ is proper and has degree $1$; in particular it is onto. If $r\notin H(K)$, then by (i) all points of $H^{-1}(r)$ contribute $+1$ to the degree, so $H^{-1}(r)$ is a single point.

Suppose that $H^{-1}(r_0)=\Phi_1\cup\Phi_2$ with disjoint non-empty compact sets $\Phi_1,\Phi_2$. Choose disjoint bounded open sets $N_j\supset\Phi_j$ with $r_0\notin H(\partial N_j)$. There is a disc $B$ about $r_0$ on which $\deg(H,N_1,\cdot)$ and $\deg(H,N_2,\cdot)$ are defined and constant. Since $K$ has no interior, $N_j\setminus K$ contains points arbitrarily close to $\Phi_j$, near which $H$ is open by (i). By (ii) there is thus $r\in B\setminus H(K)$ with a preimage in $N_j\setminus K$, and $\deg(H,N_j,r)\geq1$ by (i). So both degrees are at least $1$ on $B$, and every $r\in B\setminus H(K)$ has a preimage in $N_1$ and another one in $N_2$. This is a contradiction. Hence fibres are connected.

If $z$ is as in (i), then $z$ is isolated in its fibre, which is therefore $\{z\}$. So a fibre with more than one point is a connected compact subset of $K$, hence a subarc. Different fibres are disjoint, and $K$ contains at most countably many disjoint non-degenerate subarcs.
\end{proof}

\section{The convex potential}\label{sec:pot}

\subsection{Construction}

Let $\Q$ be the set of all $H\in\M$ for which there are $O_n\in\mathcal O$ with $\|D(H_{O_n}-H)\|_2\to0$. By Lemma~\ref{lem:compact} and \eqref{eq:infty} we then also have $H_{O_n}\to H$ locally uniformly. For $H\in\M$ we define the matrix-valued Radon measure
\[
\sigma_H=H_*\bigl(DH\,DH^{T}\,dA\bigr),\qquad\text{that is}\quad\int\varphi\,d\sigma_H=\int_\C\varphi(H)\,DH\,DH^{T}\,dA\quad(\varphi\in C_c(\R^2)).
\]
It is locally finite because $H$ is proper.

\begin{lemma}[Circle means]\label{lem:means}
Let $P\colon\R^2\to\R$ be convex, $r_0\in\R^2$, $P(r_0)=0$, and suppose that $M(\rho)=\frac1{2\pi}\int_0^{2\pi}P(r_0+\rho e^{i\theta})\,d\theta\ge0$ for all $\rho>0$. Then for a.e. $\rho>0$
\begin{equation}\label{eq:means}
M(\rho)\le\rho M'(\rho)=\frac1{2\pi}\,\Delta P\bigl(B(r_0,\rho)\bigr).
\end{equation}
\end{lemma}

\begin{proof}
$M$ is convex on $[0,\infty)$ and $M(0)=0$, which gives the inequality. The equality is the divergence theorem if $P$ is smooth, and follows for general $P$ by mollification.
\end{proof}

\begin{lemma}\label{lem:pot}
Let $H\in\Q$. Then $\sigma_H$ is absolutely continuous and there is a convex function $P=P_H\colon\R^2\to\R$, unique up to an affine function, with
\begin{equation}\label{eq:hess}
D^2P=\cof\sigma_H\quad\text{in the sense of distributions; in particular}\quad\Delta P=H_*(|DH|^2\,dA).
\end{equation}
\end{lemma}

\begin{proof}
\emph{The measure $\sigma_H$ is divergence free.} Let first $H=H_O$ and $\varphi\in C_c^\infty(\R^2)$. By Lemma~\ref{lem:stable}(a), $\varphi\circ H$ satisfies $\TC{O}$, and it has compact support. By \eqref{eq:EL2}, for $i=1,2$,
\[
0=\int_\C DH_i\cdot D(\varphi\circ H)\,dA=\sum_{j=1,2}\int\partial_j\varphi\,d(\sigma_H)_{ij}.
\]
If $H_{O_n}\to H$ as in the definition of $\Q$, then $\varphi(H_{O_n})DH_{O_n}DH_{O_n}^{T}\to\varphi(H)DH\,DH^{T}$ in $L^1$ for $\varphi\in C_c(\R^2)$, since by \eqref{eq:infty} all these functions are supported in a common disc. So $\Div\sigma_H=0$ for all $H\in\Q$.

\emph{The potential.} Write $\sigma_H=\begin{pmatrix}a&b\\b&c\end{pmatrix}$. The equations $\partial_1a+\partial_2b=0$ and $\partial_1b+\partial_2c=0$ are the compatibility conditions for the system $\partial_{11}P=c$, $\partial_{12}P=-b$, $\partial_{22}P=a$. We solve it first for the mollified measures $\cof\sigma_H*\eta_\delta$. These are smooth, positive semidefinite and satisfy the same equations, so they are the Hessians of smooth convex functions $P_\delta$, which we normalise by $P_\delta(0)=0$, $DP_\delta(0)=0$; then $P_\delta\ge0$. The numbers $\Delta P_\delta(B(0,R))$, $0<\delta<1$, are bounded for every $R$. By Lemma~\ref{lem:means} the circle means of $P_\delta$ about $0$ are locally bounded. Since $P_\delta\ge0$ is subharmonic, $P_\delta$ is locally bounded, and since it is convex, it is locally equi-Lipschitz. A locally uniform limit $P$ of a sequence $P_{\delta_n}$ is convex and satisfies \eqref{eq:hess}. Uniqueness is clear.

\emph{Absolute continuity.} $K$ does not contribute to $\sigma_H$ because $|K|=0$, and on $\C\setminus K$ the map $H$ is an injective local diffeomorphism by Lemma~\ref{lem:top}.
\end{proof}

For $H\in\Q$ and $p\in K$ we define
\[
j(H,p)=\diam\partial P_H\bigl(H(p)\bigr),\qquad J(H)=\sup_{p\in K}j(H,p).
\]
These numbers do not depend on the normalisation of $P_H$.

\begin{lemma}\label{lem:dev}
Let $H\in\Q$ and $P=P_H$.
\begin{enumerate}[(i)]
\item If $z\in\C\setminus K$, or if $z\in K$ and $H$ is harmonic near $z$, then $P$ is smooth near $H(z)$. In particular $j(H,p)=0$ if $p\in K$ and $H$ is harmonic in a neighbourhood of $p$.
\item On $\C\setminus K$ the map $f=\frac12(H+\nabla P\circ H)$ is holomorphic, with $f'=\partial_zH$.
\item $|f(z)-f(z')|\ge\frac12|H(z)-H(z')|$ for $z,z'\in\C\setminus K$.
\end{enumerate}
\end{lemma}

\begin{proof}
Let $z$ be as in (i). By Lemma~\ref{lem:top}, $H$ is a diffeomorphism of a neighbourhood of $z$ onto a neighbourhood of $H(z)$, and $H^{-1}(H(z))=\{z\}$. Since $H$ is proper, a small disc about $H(z)$ has its whole preimage in the neighbourhood of $z$. So near $H(z)$ the measure $\sigma_H$ has a smooth density, which at $H(\zeta)$ equals $BB^{T}/\det B$ with $B=DH(\zeta)$. By \eqref{eq:hess} $P$ is smooth there, and
\[
D(\nabla P\circ H)=D^2P(H)\,B=\frac{\cof B\,(\cof B)^{T}B}{\det B}=\cof B .
\]
Hence $Df=\frac12(B+\cof B)$. With $B=\begin{pmatrix}a&b\\c&d\end{pmatrix}$ this is $\frac12\begin{pmatrix}a+d&b-c\\c-b&a+d\end{pmatrix}$, the matrix of multiplication by $\partial_zH$. This proves (i) and (ii). For (iii) put $r=H(z)$, $r'=H(z')$. By monotonicity of $\nabla P$,
\[
2\bigl(f(z)-f(z')\bigr)\cdot(r-r')=|r-r'|^2+\bigl(\nabla P(r)-\nabla P(r')\bigr)\cdot(r-r')\ge|r-r'|^2 .
\]
\end{proof}

The passage from $H$ to $f$ is classical. By \eqref{eq:hess} $\det D^2P=1$ on the open set $H(\C\setminus K)$, and for solutions of this Monge-Amp\`ere equation the function $(x_1+\partial_1P)+i(x_2+\partial_2P)$ is holomorphic with respect to the underlying conformal structure; this transformation is standard in the study of the equation, which began with J\"orgens \cite{Jorgens}. G\'alvez, Mart\'inez and Mira \cite[Theorem~3 in the preprint]{GMM} classify global solutions with exactly $n$ non-removable isolated singularities, up to equiaffine transformations, in terms of conformal classes of plane domains with $n$ discs removed. Here $H(K)$ need not be finite.

\subsection{Large subdifferentials}

The next lemma is essentially contained in a theorem of Alberti, Ambrosio and Cannarsa \cite{AAC} on the singular sets of convex functions. We include the short proof for this case.

\begin{lemma}\label{lem:length}
Let $P\colon\R^2\to\R$ be convex, $D_0\subset\R^2$ compact and $\epsilon>0$. The set $\Sigma=\{r\in D_0:\diam\partial P(r)\ge\epsilon\}$ is compact and $\Hau(\Sigma)<\infty$.
\end{lemma}

\begin{proof}
Compactness follows because $\partial P$ is locally bounded and has closed graph. Let $r_0\in\Sigma$ and $v_1,v_2\in\partial P(r_0)$ with $|v_1-v_2|\ge\epsilon$. Put $P_0(r)=P(r)-P(r_0)-\frac12(v_1+v_2)\cdot(r-r_0)$. The two supporting planes give
\[
P_0(r_0+y)\ge\tfrac12|(v_1-v_2)\cdot y| ,
\]
so the circle means of $P_0$ about $r_0$ satisfy $M(\rho)\ge\epsilon\rho/\pi$. By Lemma~\ref{lem:means}, $\Delta P(B(r_0,\rho))\ge2\epsilon\rho$ for a.e. $\rho$, and hence for all $\rho>0$.

Let $0<\delta<1$. By Vitali's covering lemma there are countably many disjoint discs $B(r_l,\rho)$, $r_l\in\Sigma$, $\rho=\delta$, such that the discs $B(r_l,5\rho)$ cover $\Sigma$. Then $\sum_l10\rho\le5\epsilon^{-1}\sum_l\Delta P(B(r_l,\rho))\le5\epsilon^{-1}\Delta P(D_1)$, where $D_1$ is the closed $1$-neighbourhood of $D_0$. Let $\delta\to0$.
\end{proof}

\begin{remark}
Only the finiteness of $\Delta P$ on compact sets is used. In particular, the Hessian of $P$ may have a singular part. This is important in Section~\ref{sec:main}, where the lemma is applied to a limit of potentials along a sequence for which strong convergence of the maps is not yet known.
\end{remark}

\subsection{Limits of potentials}

\begin{lemma}\label{lem:limits}
Let $H_n,\widetilde H_n\in\Q$ with $H_n\to H_*$ locally uniformly and $\|D(H_n-\widetilde H_n)\|_2\to0$. Suppose that $P_{H_n}$, with suitable affine normalisations, converges locally uniformly to a convex function $P_*$. Then
\begin{enumerate}[(i)]
\item $\widetilde H_n\to H_*$ locally uniformly, and every subsequence has a further subsequence along which $P_{\widetilde H_n}$, with suitable affine normalisations, converges locally uniformly to $P_*$;
\item if $p_n\in K$, $p_n\to p$ and $j(\widetilde H_n,p_n)\ge\epsilon$ for infinitely many $n$, then $\diam\partial P_*(H_*(p))\ge\epsilon$;
\item if $\|D(H_n-H_*)\|_2\to0$, then $H_*\in\Q$ and $P_*-P_{H_*}$ is affine.
\end{enumerate}
Moreover, for any sequence $H_n\in\Q$ with $H_n\to H_*$ locally uniformly, a subsequence of the potentials $P_{H_n}$ converges in this sense.
\end{lemma}

\begin{proof}
\emph{Compactness of potentials.} By \eqref{eq:infty} the sets $H^{-1}(B(0,R))$, $H\in\Q$, lie in a disc depending only on $R$. So $\Delta P_H(B(0,R))\le C(R)$ for all $H\in\Q$. Subtract a supporting affine function at $0$, so that $P_H(0)=0$ and $P_H\ge0$. As in the proof of Lemma~\ref{lem:pot}, these functions are locally bounded and locally equi-Lipschitz, which gives the last statement.

(i) By Lemma~\ref{lem:compact} every subsequence of $\widetilde H_n$ has a locally uniformly convergent subsequence. Its limit has the same derivative as $H_*$, and by \eqref{eq:infty} the difference tends to $0$ at $\infty$. So $\widetilde H_n\to H_*$ locally uniformly. For $\varphi\in C_c(\R^2)$, and with a disc $B$ that contains the supports of all $\varphi\circ H_n$ and $\varphi\circ\widetilde H_n$,
\begin{multline}\label{eq:stress}
\Bigl|\int\varphi\,d\sigma_{\widetilde H_n}-\int\varphi\,d\sigma_{H_n}\Bigr|\le\sup_B|\varphi(\widetilde H_n)-\varphi(H_n)|\int_B|D\widetilde H_n|^2\,dA\\
+\sup|\varphi|\,\|D(\widetilde H_n-H_n)\|_2\bigl(\|D\widetilde H_n\|_{L^2(B)}+\|DH_n\|_{L^2(B)}\bigr)\longrightarrow0 .
\end{multline}
So any limit $\widetilde P_*$ of a subsequence of $P_{\widetilde H_n}$ has $D^2\widetilde P_*=D^2P_*$, and after changing the affine normalisations $\widetilde P_*=P_*$.

(ii) Pass to a subsequence as in (i), and choose $v_n,w_n\in\partial P_{\widetilde H_n}(\widetilde H_n(p_n))$ with $|v_n-w_n|\ge\epsilon$. These vectors are bounded, because the functions are locally equi-Lipschitz. We pass to the limit in the inequalities $P_{\widetilde H_n}(r)\ge P_{\widetilde H_n}(\widetilde H_n(p_n))+v_n\cdot(r-\widetilde H_n(p_n))$ and in those for $w_n$, using $\widetilde H_n(p_n)\to H_*(p)$.

(iii) Clearly $H_*\in\Q$. The estimate \eqref{eq:stress} with $H_*$ in place of $\widetilde H_n$ shows that $\sigma_{H_n}\to\sigma_{H_*}$ weakly as measures, so $D^2P_*=D^2P_{H_*}$.
\end{proof}

\begin{remark}\label{rem:weak}
If $H_n\to H_*$ only locally uniformly, part of the energy of $H_n$ may be lost in the limit, and we do not claim any relation between $D^2P_*$ and $\sigma_{H_*}$.
\end{remark}

\begin{corollary}\label{cor:usc}
Let $H_n,H\in\Q$ with $\|D(H_n-H)\|_2\to0$.
\begin{enumerate}[(i)]
\item If $p_n\in K$, $p_n\to p$ and $j(H_n,p_n)\ge\epsilon$, then $j(H,p)\ge\epsilon$.
\item $\limsup_nJ(H_n)\le J(H)$, and the supremum in the definition of $J(H)$ is attained.
\end{enumerate}
\end{corollary}

\begin{proof}
(i) follows from Lemma~\ref{lem:limits} with $\widetilde H_n=H_n$. For the second part of (ii) apply (i) to the constant sequence; for the first part choose $p_n$ with $j(H_n,p_n)=J(H_n)$ and use compactness of $K$.
\end{proof}

\section{Recovery of the target condition}\label{sec:rec}

\begin{lemma}\label{lem:slice}
Let $W$ be an open rectangle with sides parallel to the axes, $E\subset W$ relatively closed, and $u\colon W\to\R$ continuous with $u\in W^{1,2}_{\loc}(W\setminus E)$ and $\int_{W\setminus E}|Du|^2<\infty$. Suppose that for a.e. $y\in\R$ the set $\{q\in E:u(q)=y\}$ is countable. Then $u\in W^{1,2}_{\loc}(W)$ and $Du=0$ a.e. on $E$.
\end{lemma}

\begin{proof}
It suffices to consider the interior of a closed rectangle $R\subset W$. The set $T=\{(q_2,u(q)):q=(q_1,q_2)\in E\cap R\}$ is compact. For a.e. $y$ the section $\{q_2:(q_2,y)\in T\}$ is countable, so $|T|=0$ by Fubini's theorem. Applying Fubini's theorem in the other direction we find that
\begin{equation}\label{eq:null}
|u(E\cap R\cap l)|=0
\end{equation}
for a.e. horizontal line $l$. For a.e. $l$, in addition, $u$ is locally absolutely continuous on $(l\cap R)\setminus E$ and $\int_{(l\cap R)\setminus E}|\partial_1u|<\infty$. Fix such a line $l$ and let $I\subset l\cap R$ be a compact interval. The interval $u(I)$ is covered by $u(E\cap I)$ and the images of the components of $I\setminus E$. By \eqref{eq:null}
\[
\osc_Iu=|u(I)|\le\int_{I\setminus E}|\partial_1u|\,dq_1 .
\]
Hence $u$ is absolutely continuous on $l\cap R$, and its derivative vanishes a.e. on $E\cap l\cap R$. The same holds for vertical lines, and the claim follows from the ACL characterisation.
\end{proof}

\begin{lemma}\label{lem:closed}
Let $O_n\in\mathcal O$, $H_{O_n}\to H_*$ locally uniformly, $s\in(0,1)$, and suppose that a neighbourhood of $s$ in $(0,1)$ is contained in $O_n$ for all large $n$. Then the components of $H_*$ satisfy the target condition at $F(\gamma(s))$.
\end{lemma}

\begin{proof}
Let $W$ be a rectangle about $F(\gamma(s))$ which is admissible for $O_n$ for all large $n$. By \eqref{eq:energy} the maps $H_{O_n}\circ G$ are bounded in $W^{1,2}(W)$, and they converge uniformly to $H_*\circ G$. So $H_*\circ G\in W^{1,2}(W)$, and $D(H_{O_n}\circ G)\rightharpoonup D(H_*\circ G)$ weakly in $L^2(W)$. The condition that the gradient vanishes a.e. on $W\cap F(K)$ is preserved under weak convergence.
\end{proof}

The next lemma is the point where the special form of the target condition is used.

\begin{lemma}[Recovery]\label{lem:rec}
Let $H_*\in\M$, $O\in\mathcal O$, and let $S\subset K$ be compact with $\Hau(H_*(S))<\infty$. If the components of $H_*$ satisfy the target condition at all points of $F(\gamma(O)\setminus S)$, then they satisfy $\TC{O}$.
\end{lemma}

\begin{proof}
Let $H_*=(h_1,h_2)$ and $i\in\{1,2\}$. We claim that
\begin{equation}\label{eq:finite}
\{p\in S:h_i(p)=y\}\ \text{is finite for a.e. }y\in\R .
\end{equation}
For $n\ge1$ cover $H_*(S)$ by sets $Y_{n,1},Y_{n,2},\dots$ of diameter at most $1/n$ with $\sum_l\diam Y_{n,l}\le C$, where $C$ does not depend on $n$. Let $I_{n,l}$ be the smallest closed interval containing the $i$-th projection of $Y_{n,l}$, and $N_n(y)$ the number of $l$ with $y\in I_{n,l}$. Then $\int N_n\,dy\le C$. Fix any finite collection of $m$ distinct points of $H_*(S)$ with $i$-th coordinate $y$. For all sufficiently large $n$, no $Y_{n,l}$ can contain two of these points, so $N_n(y)\ge m$. The cardinality of the slice is therefore bounded by $\liminf_n N_n(y)$, which is finite for a.e. $y$ by Fatou's lemma. By Lemma~\ref{lem:top}(iii) there are only countably many $r$ for which $H_*^{-1}(r)$ has more than one point. We discard the $i$-th coordinates of these $r$. For the remaining $y$ every point $r\in H_*(S)$ with $r_i=y$ has exactly one preimage, and \eqref{eq:finite} follows.

Let $W$ be an admissible rectangle for $O$, $u=h_i\circ G$ on $W$, and $E=F(S)\cap W$. By assumption $u\in W^{1,2}_{\loc}(W\setminus E)$ and $Du=0$ a.e. on $(W\cap F(K))\setminus E$, so $\int_{W\setminus E}|Du|^2\le\int_{G(W)}|DH_*|^2<\infty$. As $F$ is injective, \eqref{eq:finite} shows that $\{q\in E:u(q)=y\}$ is finite for a.e. $y$. By Lemma~\ref{lem:slice} $u\in W^{1,2}_{\loc}(W)$ and $Du=0$ a.e. on $E$, hence a.e. on $W\cap F(K)$.
\end{proof}

\section{Moving intervals}\label{sec:move}

Fix $O\in\mathcal O$ and $n\ge1$. For $1\le i\le n$ let $I_i=[\frac{i-1}n,\frac in]$, let $a_i$ be the centre of $I_i$, and for $\tau\in[0,1]$ put
\[
D_i(\tau)=\Bigl[a_i-\frac\tau n,\,a_i+\frac\tau n\Bigr]\cap[0,1].
\]
For $t=(t_1,\dots,t_n)\in[0,1]^n$ let
\begin{equation}\label{eq:Ot}
O_t=O\setminus\bigcup_{i:\,t_i>0}D_i(t_i)\in\mathcal O,\qquad H_t=H_{O_t}.
\end{equation}

\begin{lemma}\label{lem:cont}
The map $t\mapsto D(H_t-\id)\in L^2(\C)$ is continuous on $[0,1]^n$.
\end{lemma}

\begin{proof}
Let $t^k\to t$. Starting with an arbitrary subsequence, we will find a further subsequence along which the asserted convergence holds. By Lemma~\ref{lem:compact} we may assume that $H_{t^k}\to H_*$ locally uniformly and $D(H_{t^k}-\id)\rightharpoonup D(H_*-\id)$. Let $E_0\subset[0,1]$ be the finite set that consists of the points $a_i$, the endpoints of the intervals $D_i(t_i)$, and the endpoints of the components of $O$.

\emph{Lower bound.} Every point $s\in O_t\setminus E_0$ has a neighbourhood that is contained in $O_{t^k}$ for all large $k$; note that $D_i(t^k_i)$ shrinks to $a_i\in E_0$ if $t_i=0$. By Lemma~\ref{lem:closed}, $H_*$ satisfies the target condition at the points of $F(\gamma(O_t\setminus E_0))$. By Lemma~\ref{lem:rec} with $S=\gamma(E_0)$, which is finite, the components of $H_*$ satisfy $\TC{O_t}$. So they are competitors for $O_t$, and
\[
m(O_t)\le\|D(H_*-\id)\|_2^2\le\liminf_km(O_{t^k}).
\]

\emph{Upper bound.} Let $r_1,\dots,r_N$ be the distinct points of $H_t(\gamma(E_0))$. For small $\rho>0$ the discs $B(r_l,2\rho)$ are disjoint. Define $\psi_\rho\colon\R^2\to\R^2$ by
\[
\psi_\rho(r_l+y)=r_l+\min\{1,\max\{0,|y|/\rho-1\}\}\,y\quad(|y|<2\rho),\qquad\psi_\rho(r)=r\ \text{ if }r\notin\bigcup_lB(r_l,2\rho).
\]
Its Lipschitz constant is bounded by an absolute constant, and $\psi_\rho$ is constant on $B(r_l,\rho)$. The components of $\psi_\rho\circ H_t$ satisfy $\TC{O_t}$ by Lemma~\ref{lem:stable}(a), and they are constant in a neighbourhood of every point of $\gamma(E_0)$. For large $k$ the set $O_{t^k}\setminus O_t$ is contained in a given neighbourhood of $E_0$. So by Lemma~\ref{lem:stable}(c) the components of $\psi_\rho\circ H_t$ are competitors for $O_{t^k}$ if $k$ is large, and
\[
\limsup_km(O_{t^k})^{1/2}\le\|D(\psi_\rho\circ H_t-\id)\|_2\le m(O_t)^{1/2}+C\Bigl(\int_{\{H_t\in\bigcup_lB(r_l,2\rho)\}}|DH_t|^2\,dA\Bigr)^{1/2}.
\]
As $\rho\to0$ the last integral tends to $\int_{\{H_t\in\{r_1,\dots,r_N\}\}}|DH_t|^2dA=0$, because the gradient of a Sobolev function vanishes a.e. on its level sets. So $\limsup_km(O_{t^k})\le m(O_t)$.

Together, $H_*$ is a minimiser for $O_t$, so $H_*=H_t$, and the norms converge. Weak convergence and convergence of norms imply strong convergence.
\end{proof}

\section{Removal of large subdifferentials at small cost}\label{sec:main}

\begin{proposition}\label{prop:main}
Let $O\in\mathcal O$, $\epsilon>0$ and $\eta>0$. There is $O'\in\mathcal O$ with $O'\subset O$,
\[
m(O)-m(O')<\eta\qquad\text{and}\qquad J(H_{O'})<\epsilon .
\]
\end{proposition}

\begin{proof}
\emph{Step 1: choice of the intervals.} Let $n\ge1$ and use the notation \eqref{eq:Ot}. For $1\le i\le n$ let
\[
B_i=\bigl\{t\in[0,1]^n:\ j(H_t,p)\ge\epsilon\ \text{for some }p\in\gamma(I_i)\bigr\}.
\]
By Lemma~\ref{lem:cont} and Corollary~\ref{cor:usc}(i), $B_i$ is closed. Define $\alpha_i\colon[0,1]^n\to[0,1]$ by
\[
\alpha_i(t)=\max\bigl\{0,\,1-2n\,d_i(t)\bigr\},\qquad d_i(t)=\min_{s\in B_i}\|D(H_t-H_s)\|_2 ,
\]
and $\alpha_i=0$ if $B_i=\emptyset$. By Lemma~\ref{lem:cont} the functions $\alpha_i$ are continuous. They have the properties
\begin{gather}
t\in B_i\ \Longrightarrow\ \alpha_i(t)=1,\label{eq:a1}\\
\alpha_i(t)>0\ \Longrightarrow\ \text{there is }s\in B_i\text{ with }\|D(H_t-H_s)\|_2<\tfrac1n .\label{eq:a2}
\end{gather}
By Brouwer's fixed point theorem there is $t=t^{(n)}\in[0,1]^n$ with $t_i=\alpha_i(t)$ for $i=1,\dots,n$. Put $O_n=O_{t^{(n)}}$ and $H_n=H_{O_n}$.

\emph{Step 2: $J(H_n)<\epsilon$ for every $n$.} Otherwise, by Corollary~\ref{cor:usc}(ii), there is $p\in K$ with $j(H_n,p)\ge\epsilon$. Let $p\in\gamma(I_i)$. Then $t^{(n)}\in B_i$, so $t^{(n)}_i=1$ by \eqref{eq:a1}. The interval $D_i(1)$ contains $I_i$ in its interior relative to $[0,1]$. So $p$ has a neighbourhood in $\C$ that does not meet $\gamma(O_n)$. All smooth functions with compact support in this neighbourhood satisfy $\TC{O_n}$, and by \eqref{eq:EL2} $H_n$ is harmonic near $p$. Lemma~\ref{lem:dev}(i) gives $j(H_n,p)=0$, a contradiction.

\emph{Step 3: $m(O_n)\to m(O)$.} We show that every subsequence has a further subsequence with this property. Given a subsequence, we pass to a further one, again denoted by $H_n$, such that $H_n\to H_*\in\M$ as in Lemma~\ref{lem:compact} and $P_{H_n}\to P_*$ as in Lemma~\ref{lem:limits}. This subsequence, $H_*$ and $P_*$ are now fixed. Let
\[
S_n=\gamma\Bigl(\bigcup_{i:\,t^{(n)}_i>0}D_i(t^{(n)}_i)\Bigr),\qquad S=\bigcap_{N}\overline{\bigcup_{n\ge N}S_n}\subset K .
\]
We claim that
\begin{equation}\label{eq:claim}
\diam\partial P_*(H_*(p))\ge\epsilon\qquad\text{for all }p\in S .
\end{equation}
Let $p\in S$. There are infinitely many $n$ and points $p_n\in S_n$ with $p_n\to p$ along these $n$. Let $p_n\in\gamma(D_i(t^{(n)}_i))$ with $i=i(n)$ and $t^{(n)}_i>0$. Since $t^{(n)}_i=\alpha_i(t^{(n)})$, \eqref{eq:a2} gives $s\in B_i$ such that $\widetilde H_n=H_s$ satisfies
\[
\|D(H_n-\widetilde H_n)\|_2<\frac1n,\qquad j(\widetilde H_n,\widetilde p_n)\ge\epsilon\ \text{ for some }\widetilde p_n\in\gamma(I_i).
\]
The parameters of $p_n$ and $\widetilde p_n$ differ by at most $2/n$, so $\widetilde p_n\to p$. Now \eqref{eq:claim} follows from Lemma~\ref{lem:limits}(ii); note that $P_*$ does not depend on $p$.

By \eqref{eq:claim} and Lemma~\ref{lem:length} with $D_0=H_*(K)$ we have $\Hau(H_*(S))<\infty$.

Let $s\in O$ with $\gamma(s)\notin S$. By the definition of $S$ a neighbourhood of $s$ is contained in $O_n$ for all large $n$, so by Lemma~\ref{lem:closed} the components of $H_*$ satisfy the target condition at $F(\gamma(s))$. By Lemma~\ref{lem:rec} they satisfy $\TC{O}$. Hence they are competitors for $O$, and
\[
m(O)\le\|D(H_*-\id)\|_2^2\le\liminf_nm(O_n)\le\limsup_nm(O_n)\le m(O),
\]
where the last inequality is Lemma~\ref{lem:pyth}. This proves Step~3. The proposition follows with $O'=O_n$ and $n$ large.
\end{proof}

\begin{remark}\label{rem:mech}
The length estimate is applied to the image of $S$ under the limit map $H_*$, and $H_*$ is the map for which the target condition has to be proved. This is why the intervals are chosen depending on the solution. No information on the size of $S$ itself, or of $F(S)$, is obtained or needed; for instance, $S=K$ is not excluded by the argument.
\end{remark}

\begin{remark}\label{rem:counter}
To see why recovery matters, let $K=[0,1]\times\{0\}$ with its natural parametrisation. Replace $\TC{O}$ by the requirement that $u$ be constant on each component of $\gamma(O)$. This linear condition is stable under Lipschitz composition and the truncations in Lemma~\ref{lem:stable}. In the existence proof, convergence in $W^{1,2}_{\loc}$ gives convergence of the traces in $L^2(K)$. The continuous representative obtained by truncation is then constant on each required interval. The maximum principle and the construction of the potential apply without change.

Here $H_O=(u,x_2)$ since $x_2$ satisfies the constraint. Write $w=u-x_1$, $\varphi=\chi x_1$ and $V=\partial_2P\circ H_O-x_2$ off $K$. The computation in Lemma~\ref{lem:dev} gives $\partial_1V=-\partial_2w$ and $\partial_2V=\partial_1w$. Since $w+\varphi=u$ near $K$, this is an admissible variation, and $m(O)=-\int Dw\cdot D\varphi$. Integrating $Dw\cdot D\varphi=\partial_2(V\partial_1\varphi)-\partial_1(V\partial_2\varphi)$ over $|x_2|>\delta$ gives
\[
m(O)=\lim_{\delta\downarrow0}\int_\R
\big[(V\partial_1\varphi)(x,\delta)-(V\partial_1\varphi)(x,-\delta)\big]\,dx .
\]
The integrands have common compact support and are uniformly bounded for small $\delta$ by local boundedness of the subgradients. They tend to zero off $[0,1]$. On $[0,1]$ we have $\partial_1\varphi=1$ near the segment, and all cluster points of $\nabla P(H_O(x,\pm\delta))$ lie in $\partial P(H_O(x,0))$. Applying Fatou's lemma to a common integrable upper bound minus the integrand gives
\[
m(O)\le\int_0^1\diam\partial P\bigl(H_O(x,0)\bigr)\,dx\le J(H_O).
\]
For $O=(0,1)$ the minimum is positive since $x_1$ violates the constraint. Thus Proposition~\ref{prop:main} fails for this problem. Recovery already fails with $S=K$ and $H_*=\id$. Its image of $S$ has finite length and there is no condition to check off $S$, yet the first coordinate is not constant on $\gamma(O)$.
\end{remark}

\section{Proof of the local theorem}\label{sec:iter}

\begin{proof}[Proof of Theorem~\ref{thm:local}]
Let $O_0=(0,1)$ and $m_0=m(O_0)$. By Lemma~\ref{lem:pos}, $m_0>0$.

\emph{Step 1: iteration.} We construct $O_0\supset O_1\supset O_2\supset\cdots$ in $\mathcal O$ and numbers $\beta_0>\beta_1>\cdots>0$ with $\beta_0<m_0/2$. If $O_{k-1}$ and $\beta_{k-1}$ are given, $k\ge1$, Proposition~\ref{prop:main} yields $O_k\subset O_{k-1}$ with
\[
m(O_{k-1})-m(O_k)<\tfrac12\beta_{k-1},\qquad J(H_{O_k})<2^{-k}.
\]
By Corollary~\ref{cor:usc}(ii) there is $\rho_k>0$ such that
\begin{equation}\label{eq:protect}
\widetilde H\in\Q,\quad\|D(\widetilde H-H_{O_k})\|_2\le\rho_k\quad\Longrightarrow\quad J(\widetilde H)<2^{-k}.
\end{equation}
Now choose $\beta_k$ with $0<\beta_k<\min\{\frac12\beta_{k-1},\rho_k^2\}$.

Since $\beta_{l+1}<\frac12\beta_l$, for $l>k$ we have $m(O_k)-m(O_l)<\frac12\sum_{i\ge k}\beta_i\le\beta_k$, and by Lemma~\ref{lem:pyth}
\[
\|D(H_{O_l}-H_{O_k})\|_2^2=m(O_k)-m(O_l)<\beta_k .
\]
So $(D(H_{O_k}-\id))_k$ is a Cauchy sequence in $L^2$. By Lemma~\ref{lem:compact} and \eqref{eq:infty}, $H_{O_k}$ converges locally uniformly to a map $H\in\Q$, and
\[
\|D(H-\id)\|_2^2=\lim_km(O_k)\ge\tfrac12m_0>0,\qquad\|D(H-H_{O_k})\|_2^2\le\beta_k<\rho_k^2\quad(k\ge1).
\]
By \eqref{eq:protect} $J(H)<2^{-k}$ for all $k\ge1$, that is, $J(H)=0$.

\emph{Step 2: the conformal map.} Let $P=P_H$. For $r\in H(K)$ the set $\partial P(r)$ is a single point because $J(H)=0$, and for $r\in H(\C\setminus K)$ this holds by Lemma~\ref{lem:dev}(i). Since $H$ is onto, $\partial P$ is everywhere a single point, and $P\in C^1(\R^2)$. Therefore
\[
f=\tfrac12\bigl(H+\nabla P\circ H\bigr)
\]
is continuous on $\C$. By Lemma~\ref{lem:dev} and continuity, $f$ is holomorphic on $\C\setminus K$ and
\begin{equation}\label{eq:lower}
|f(z)-f(z')|\ge\tfrac12|H(z)-H(z')|\qquad(z,z'\in\C).
\end{equation}
So $f$ is proper. By \eqref{eq:infty}, $f'(z)=\partial_zH(z)=1+O(|z|^{-2})$ and $f(z)=z+c+O(1/|z|)$ as $z\to\infty$.

\emph{Step 3: $f$ is injective.} Let $f(z)=f(z')$ and $z\ne z'$. By \eqref{eq:lower} $H(z)=H(z')$, and by Lemma~\ref{lem:top}(iii) $\ell=H^{-1}(H(z))$ is a non-degenerate subarc of $K$. Since $f$ is a function of $H$, $f$ is constant on $\ell$. Let $g\colon\D\to\Sph\setminus K$ be a Riemann map. As $K$ is locally connected, $g$ extends continuously to $\overline\D$ with $g(\T)=K$. Put $\zeta_\infty=g^{-1}(\infty)$. The relative interior of $\ell$ is relatively open in $K$, so $f\circ g$ takes a constant value $c$ on a non-empty open arc of $\T$. Near this arc, Schwarz reflection extends $f\circ g-c$ holomorphically across the circle. The extension vanishes on the arc. By the identity theorem $f\circ g-c$ vanishes throughout $\D\setminus\{\zeta_\infty\}$. Hence $f$ is constant on $\C\setminus K$, contradicting its behaviour at $\infty$.

\emph{Step 4: conclusion.} $f$ is a proper continuous injective map of the plane into itself, hence a homeomorphism of $\C$, and it extends to an element of $\CH(K)$. Suppose that it is a M\"obius map. Then $f(z)=z+c$ and $\partial_zH=f'=1$ on $\C\setminus K$. For $u=H-\id$ this means $\partial_zu=0$ on $\C\setminus K$. Since $u\in W^{1,2}_{\loc}(\C)$ and $|K|=0$, $\partial_zu=0$ in $\C$ in the sense of distributions. By Weyl's lemma $\bar u$ is an entire function, and it tends to $0$ at $\infty$. So $u=0$, contradicting $\|Du\|_2^2\ge\frac12m_0$. Hence $f$ is not a M\"obius map, and $K$ is non-removable.
\end{proof}

\begin{proof}[Proof of Corollary~\ref{cor:local}]
By Lemma~\ref{lem:elem}, $A$ and its compact subarcs are removable and have zero area. Let $p\in A\cap V$ be an interior point of $A$. After composing with M\"obius maps we may assume that $A\subset\C$ and $F(p)\ne\infty$. If $F$ were not conformal in any neighbourhood of $p$, Theorem~\ref{thm:local}, applied on a small disc $U\subset V$ about $p$, would give a non-removable subarc of $A$. So $F$ is conformal near every interior point of $A$ in $V$. The at most two endpoints of $A$ in $V$ are isolated singularities at which $F$ is continuous. So $F$ is holomorphic in $V$, and it is injective.
\end{proof}

\begin{proof}[Proof of Corollary~\ref{cor:union}]
Let $E=A_1\cup\dots\cup A_n$ and $F\in\CH(E)$. Let $p\in A_i$ be not an endpoint of any of the arcs. Then $p$ has a neighbourhood $V$ with $V\cap E\subset A_i$, and $F$ is conformal on $V$ by Corollary~\ref{cor:local}. So $F$ is conformal off the finite set of all endpoints, and since it is continuous it is conformal on $\Sph$, that is, a M\"obius map.
\end{proof}

\begin{proof}[Proof of Corollary~\ref{cor:sub}]
Let $\alpha\subset\Gamma$ be a compact subarc containing $p$ in its relative interior, and suppose that $\alpha$ is removable. Choose a neighbourhood $V$ of $p$ with $V\cap\Gamma\subset\alpha$. Then $F|_V$ is conformal on $V\setminus\alpha$, and by Corollary~\ref{cor:local} it is conformal on $V$. This contradicts the assumption on $p$.
\end{proof}

\section{Proof of the welding theorem}\label{sec:global}

\begin{definition}\label{def:rigid}
A Jordan curve $\Gamma$ is \emph{rigid} if for every $F\in\CH(\Gamma)$ there is a M\"obius map $M$ with $F(\Gamma)=M(\Gamma)$.
\end{definition}

\begin{lemma}\label{lem:fibre}
Let $\Gamma,\Gamma'$ be Jordan curves. They have the same welding, for suitable labellings of their complementary domains and suitable Riemann maps, if and only if $\Gamma'=F(\Gamma)$ for some $F\in\CH(\Gamma)$. Consequently, $\Gamma$ is determined by its welding up to M\"obius maps if and only if $\Gamma$ is rigid, and removable curves are rigid.
\end{lemma}

This is well known; see \cite[Proposition~5.21 and Corollary~5.22]{Younsi15}. We recall the argument.

\begin{proof}
If $\Phi,\Psi$ are Riemann maps for $\Gamma$ with welding $h$ and $F\in\CH(\Gamma)$, then $F\circ\Phi$ and $F\circ\Psi$ are Riemann maps for $F(\Gamma)$ with welding $h$. Conversely, if $\Phi',\Psi'$ are Riemann maps for $\Gamma'$ with $\Psi'^{-1}\circ\Phi'=\Psi^{-1}\circ\Phi$ on $\T$, then $\Phi'\circ\Phi^{-1}$ and $\Psi'\circ\Psi^{-1}$ agree on $\Gamma$ and define an element of $\CH(\Gamma)$ which maps $\Gamma$ onto $\Gamma'$. The remaining statements are immediate.
\end{proof}

By Lemma~\ref{lem:fibre}, Theorem~\ref{thm:main} is equivalent to the statement that a non-removable Jordan curve is not rigid.

\begin{lemma}\label{lem:small}
Let $K_n\subset\C$ be non-removable compact sets with $K_n\subset B(p_n,\delta_n)$, where the points $p_n$ are bounded and $\delta_n\to0$. There are $f_n\in\CH(K_n)$ which are not M\"obius and converge to the identity uniformly on $\Sph$.
\end{lemma}

\begin{proof}
Let $f_n\in\CH(K_n)$ be not M\"obius. After composition with a M\"obius map, $f_n(z)=z+O(1/z)$ near $\infty$. Then
\[
g_n(\zeta)=\delta_n^{-1}\bigl(f_n(p_n+\delta_n\zeta)-p_n\bigr)=\zeta+\sum_{k\ge1}b_{n,k}\zeta^{-k}
\]
is univalent in $|\zeta|>1$, and the area theorem gives $\sum_kk|b_{n,k}|^2\le1$. By the Cauchy-Schwarz inequality $|g_n(\zeta)-\zeta|\le\bigl(\sum_k4^{-k}/k\bigr)^{1/2}<1$ for $|\zeta|\ge2$. So $|f_n(z)-z|\le\delta_n$ for $|z-p_n|\ge2\delta_n$. Since $f_n$ is a homeomorphism fixing $\infty$, it maps $B(p_n,2\delta_n)$ onto the bounded domain with boundary $f_n(\partial B(p_n,2\delta_n))\subset B(p_n,4\delta_n)$. So $|f_n(z)-z|\le6\delta_n$ for all $z\in\C$.
\end{proof}

\begin{lemma}\label{lem:stab}
Let $\Gamma$ be a Jordan curve for which the group $\Stab(\Gamma)=\{S\in\CH(\Gamma):S(\Gamma)=\Gamma\}$ is uncountable. Then $\Gamma$ is a quasicircle.
\end{lemma}

\begin{proof}
$\Stab(\Gamma)$ is a group because $S^{-1}$ is conformal off $S(\Gamma)=\Gamma$. Let $\Phi,\Psi,h$ be Riemann maps and welding of $\Gamma$, and let $\Stab_0(\Gamma)$ be the subgroup of index at most $2$ of maps that preserve $\Omega$. For $S\in\Stab_0(\Gamma)$ put $A=\Phi^{-1}S\Phi\in\Aut(\D)$ and $B=\Psi^{-1}S\Psi\in\Aut(\D^*)$. On $\T$ we have $B=hAh^{-1}$. Conversely, if $A\in\Aut(\D)$ and $hAh^{-1}$ is the boundary map of some $B\in\Aut(\D^*)$, then $\Phi A\Phi^{-1}$ and $\Psi B\Psi^{-1}$ agree on $\Gamma$ and define an element of $\Stab_0(\Gamma)$. So $S\mapsto A$ is an isomorphism of $\Stab_0(\Gamma)$ onto
\[
L=\{A\in\Aut(\D):hAh^{-1}\in\Aut(\D^*)|_\T\}.
\]

\emph{$L$ is closed in $\Aut(\D)$.} If $A_n\in L$ and $A_n\to A$ in $\Aut(\D)$, then $hA_nh^{-1}\to hAh^{-1}$ uniformly on $\T$. The limit is a homeomorphism, so the images of three fixed points converge to three distinct points, and the maps in $\Aut(\D^*)$ converge to an element of $\Aut(\D^*)$ with boundary map $hAh^{-1}$.

\emph{One-parameter groups.} $L$ is uncountable, and a discrete subset of $\Aut(\D)$ is countable. So the Lie group $L$ has positive dimension and contains a non-trivial one-parameter group $(A_s)_{s\in\R}$. Then $B_s=hA_sh^{-1}$ defines a non-trivial continuous one-parameter group in $\Aut(\D^*)$. The numbers of fixed points on $\T$ of the two groups are equal. After composing $h$ on both sides with M\"obius maps, which preserves quasisymmetry, and making the same linear change of time $s\mapsto as$, $a\ne0$, in both groups, we have one of the following cases.
\begin{enumerate}[(1)]
\item No fixed points: $A_s$ is the rotation by the angle $s$ and $B_s$ a rotation group with the same minimal period, so $B_s$ is the rotation by $\pm s$. From $h(e^{is})=B_sh(1)$ and since $h$ preserves the orientation, $h$ is a rotation.
\item One fixed point: on $\R\cup\{\infty\}$ we have $A_s(x)=x+s$, $B_s(x)=x+cs$ with $c\ne0$ and $h(\infty)=\infty$. So $h(s)=h(0)+cs$ is affine.
\item Two fixed points: $A_s(x)=e^sx$, $B_s(x)=e^{cs}x$, $h(0)=0$, $h(\infty)=\infty$, and $h$ is increasing. So $c>0$, $h(x)=c_+x^c$ for $x>0$ and $h(x)=-c_-|x|^c$ for $x<0$, with $c_\pm>0$. For $t>0$ the quotient
\[
\frac{h(x+t)-h(x)}{h(x)-h(x-t)}
\]
depends only on $x/t$. It is a continuous positive function of $x/t$ and tends to $1$ as $x/t\to\pm\infty$. So it is bounded above and below by positive constants.
\end{enumerate}
In all cases $h$ is quasisymmetric.

\emph{Conclusion.} Let $Q$ be a quasiconformal self-map of $\D$ with boundary values $h$, and let $W$ be a quasiconformal map of $\Sph$ whose Beltrami coefficient is that of $Q^{-1}$ on $\D$ and $0$ on $\D^*$. Then $\Gamma_0=W(\T)$ is a quasicircle, $W\circ Q$ and $W|_{\D^*}$ are Riemann maps for $\Gamma_0$, and their welding is $W^{-1}\circ W\circ Q=h$. By Lemma~\ref{lem:fibre} there is $F\in\CH(\Gamma)$ with $F(\Gamma)=\Gamma_0$. Then $F^{-1}\in\CH(\Gamma_0)$ is a M\"obius map, because quasicircles are removable. So $\Gamma$ is a quasicircle.
\end{proof}

\begin{proof}[Proof of Theorem~\ref{thm:main}]
Let $\Gamma$ be a non-removable Jordan curve and suppose that $\Gamma$ is rigid. We may assume that $\infty\notin\Gamma$.

\emph{Step 1: small elements.} Let $F\in\CH(\Gamma)$ be not M\"obius. There is $p\in\Gamma$ such that $F$ is not conformal in any neighbourhood of $p$. By Corollary~\ref{cor:sub} there are non-removable subarcs $K_n\subset\Gamma$ with $p\in K_n\subset B(p,\delta_n)$ and $\delta_n\to0$. Lemma~\ref{lem:small} gives maps $f_n\in\CH(K_n)\subset\CH(\Gamma)$ which are not M\"obius and converge uniformly to the identity.

\emph{Step 2: normalised maps.} Fix three distinct points of $\Sph$. For a homeomorphism $G$ of $\Sph$ let $\nu(G)=M_G\circ G$, where $M_G$ is the M\"obius map for which $\nu(G)$ fixes the three points. The map $\nu$ is continuous with respect to uniform convergence, and $\nu(M\circ G)=\nu(G)$ for M\"obius maps $M$. Let
\[
N=\nu(\CH(\Gamma))=\{G\in\CH(\Gamma):G\text{ fixes the three points}\}.
\]
The group of homeomorphisms of $\Sph$ is a Polish group with the topology of uniform convergence, and $N$ is a closed subset, because locally uniform limits of holomorphic maps are holomorphic. So $N$ is a Polish space. We have $\nu(f_n)\in N$, $\nu(f_n)\to\nu(\id)=\id$, and $\nu(f_n)\ne\id$ since $f_n$ is not M\"obius. So $\id$ is not an isolated point of $N$.

\emph{Step 3: homogeneity.} Let $G\in\CH(\Gamma)$. As $\Gamma$ is rigid, $G(\Gamma)=M(\Gamma)$ for a M\"obius map $M$. Then $S=M^{-1}\circ G\in\Stab(\Gamma)$ and $\nu(G)=\nu(S)$. Hence $N=\nu(\Stab(\Gamma))$. For $S\in\Stab(\Gamma)$ define
\[
R_S\colon N\to N,\qquad R_S(G)=\nu(G\circ S);
\]
note that $G\circ S$ is conformal off $S^{-1}(\Gamma)\cup\Gamma=\Gamma$. $R_S$ is continuous, and $R_{S^{-1}}(R_S(G))=\nu(M_{G\circ S}\circ G\circ S\circ S^{-1})=\nu(G)=G$. So $R_S$ is a homeomorphism of $N$ with inverse $R_{S^{-1}}$, and $R_S(\id)=\nu(S)$. Since every point of $N$ is of the form $\nu(S)$, and $\id$ is not isolated, $N$ has no isolated points.

\emph{Step 4: conclusion.} A non-empty Polish space without isolated points is uncountable by the Baire category theorem. So $N$ is uncountable, and since $N=\nu(\Stab(\Gamma))$, $\Stab(\Gamma)$ is uncountable. By Lemma~\ref{lem:stab} $\Gamma$ is a quasicircle, hence removable, a contradiction. So $\Gamma$ is not rigid. The second statement of the theorem follows from Lemma~\ref{lem:fibre}.
\end{proof}

\begin{remark}
The curves supplied by Theorem~\ref{thm:main} are not explicit: the proof shows that rigidity is impossible, but it does not say which $F\in\CH(\Gamma)$ satisfies the conclusion.
\end{remark}

\section{The size of a welding fibre}\label{sec:mult}

Fix three distinct points of $\Sph$ and denote the normalisation of Section~\ref{sec:global} by $\nu$. For a compact set $D\subset\Sph$ put
\[
N(D)=\nu(\CH(D)).
\]
This is a Polish space in the topology of uniform convergence. Indeed, it is the subspace of homeomorphisms fixing the three points and conformal off $D$. Both conditions are closed in the group of homeomorphisms, the second by local uniform convergence in conformal charts. The identity belongs to $N(D)$.

\subsection{Counting normalised maps}

We first record how to perturb an arbitrary point of $N(D)$. For $G\in\CH(D)$ we have $G^{-1}\in\CH(G(D))$. In particular, if $D$ is non-removable, so is $G(D)$. Otherwise $G^{-1}$ would be M\"obius, and removability is invariant under M\"obius transformations.

\begin{lemma}\label{lem:perfect}
Suppose that $D\subset\Sph$ is compact and non-removable. If $D$ is a Jordan curve or is totally disconnected, then $N(D)$ has no isolated points.
\end{lemma}

\begin{proof}
Fix $G\in N(D)$ and put $D'=G(D)$. We show that $D'$ contains non-removable compact sets of arbitrarily small diameter.

If $D'$ is a Jordan curve, choose a non-M\"obius $T\in\CH(D')$. Then $E(T)\ne\emptyset$, and Corollary~\ref{cor:sub} applies at any point of $E(T)$. This gives the required subarcs.

If $D'$ is totally disconnected, it admits finite partitions into relatively clopen sets of arbitrarily small diameter. Indeed, a compact totally disconnected metric space has a clopen basis, so a finite clopen cover by small sets can be refined to such a partition. At least one part must be non-removable. To see this, take disjoint open neighbourhoods of the finitely many parts. If every part were removable, every $T\in\CH(D')$ would be conformal on each of these neighbourhoods by the classical locality theorem for a neighbourhood containing the whole removable set \cite[Proposition~11]{Younsi16}. Here one uses planar coordinates in source and target on sufficiently small neighbourhoods of each compact piece. Thus $T$ would be M\"obius, a contradiction.

In either case, choose a fixed M\"obius map $M$ with $M(D')\subset\C$. The small compact sets just obtained have images of arbitrarily small Euclidean diameter in the bounded set $M(D')$. Apply Lemma~\ref{lem:small} to a sequence of such images with diameters tending to zero and conjugate back by $M$. This gives non-M\"obius maps $g_j\in\CH(D')$ tending uniformly to $\id$. Since $g_j\circ G\in\CH(D)$,
\[
G_j=\nu(g_j\circ G)\in N(D),\qquad G_j\longrightarrow G.
\]
If $G_j=G$, cancellation of $G$ shows that $g_j$ is M\"obius. Hence $G$ is not isolated.
\end{proof}

\begin{proof}[Proof of Theorem~\ref{thm:cardinality}]
For removable curves the assertion follows from Lemma~\ref{lem:fibre}. Let $\Gamma$ be non-removable. Its stabiliser is at most countable by Lemma~\ref{lem:stab}, since quasicircles are removable. By Lemma~\ref{lem:perfect}, $N(\Gamma)$ is a non-empty Polish space without isolated points. It therefore has cardinality $2^{\aleph_0}$ \cite{Kechris}.

By Lemma~\ref{lem:fibre}, $G\mapsto[G(\Gamma)]$ maps $N(\Gamma)$ onto the welding fibre, since postcomposition by a M\"obius map leaves the class $[G(\Gamma)]$ unchanged. Suppose that $G_1,G_2\in N(\Gamma)$ and $M(G_1(\Gamma))=G_2(\Gamma)$ for a M\"obius map $M$. Then
\begin{equation}\label{eq:orbit}
S=G_2^{-1}\circ M\circ G_1\in\Stab(\Gamma),
\qquad G_1=\nu(G_2\circ S).
\end{equation}
Indeed, $S$ preserves $\Gamma$, and each factor is conformal on the corresponding complementary domains. The second equality follows from $\nu(M\circ G_1)=G_1$. Thus for fixed $G_2$ there are at most countably many possible $G_1$. If $\kappa$ is the cardinality of the welding fibre, then $2^{\aleph_0}\le\kappa\cdot\aleph_0$ and $\kappa\le 2^{\aleph_0}$. Hence $\kappa=2^{\aleph_0}$.
\end{proof}

\subsection{A totally disconnected set of possible singularities}

For the local conclusion we need to control where the map constructed in Section~\ref{sec:iter} can fail to be conformal. In the notation of that section, the limiting map is conformal off $\bigcap_k\overline{\gamma(O_k)}$. We arrange for this intersection to contain no non-degenerate subarc.

\begin{lemma}\label{lem:thin}
Under the hypotheses of Theorem~\ref{thm:local}, the subarc $K$ contains a totally disconnected, non-removable compact set.
\end{lemma}

\begin{proof}
Use the notation of the proof of Theorem~\ref{thm:local}. Start with $O_0=(0,1)$, $m_0=m(O_0)>0$ and $0<\beta_0<m_0/2$ as before. At step $k\ge1$ take $O=O_{k-1}$ and $n=k$ in \eqref{eq:Ot}. Write $a_{k,i}=(i-\frac12)/k$ for the centres of the $k$ grid intervals. When $t=(0,\dots,0)$ no point is deleted. Since $m(O_t)$ is continuous by Lemma~\ref{lem:cont}, we can choose $\tau_k>0$ sufficiently small that $V_k=O_{(\tau_k,\ldots,\tau_k)}$ satisfies
\[
m(O_{k-1})-m(V_k)<\tfrac14\beta_{k-1}.
\]
Each $a_{k,i}$ now has a neighbourhood disjoint from $V_k$. We need continuity only for this fixed finite grid. In particular, we impose no lower bound on $\tau_k$ as $k\to\infty$.

Apply Proposition~\ref{prop:main} to $V_k$ to obtain $O_k\subset V_k$ with
\[
m(V_k)-m(O_k)<\tfrac14\beta_{k-1},\qquad J(H_{O_k})<2^{-k}.
\]
The two losses add up to less than $\beta_{k-1}/2$. Choose $\rho_k$ for this new $H_{O_k}$ as in \eqref{eq:protect} and then $0<\beta_k<\min\{\beta_{k-1}/2,\rho_k^2\}$. The sets are nested, so Lemma~\ref{lem:pyth} gives exactly the same estimates as in Step~1 of Section~\ref{sec:iter}. In particular $H_{O_k}$ tends locally uniformly and in the gradient norm to $H\in\Q$ with
\[
J(H)=0,\qquad \|D(H-\id)\|_2^2\ge m_0/2.
\]
Steps~2-4 of that proof give a non-M\"obius homeomorphism $f=\frac12(H+\nabla P_H\circ H)$ of the sphere, conformal off $K$.

Take closures in $[0,1]$ and define
\[
T=\bigcap_{k\ge1}\overline{O_k},\qquad L=\gamma(T).
\]
Since $\overline{O_k}\subset\overline{V_k}$, the compact set $T$ omits all the centres $a_{k,i}$, whose union over $k$ is dense in $[0,1]$. Hence $T$ contains no non-degenerate interval, and $L$ is totally disconnected.

Let $z\in K\setminus L$. For some $k$, $z\notin\gamma(\overline{O_k})$. Choose a disc $B$ about $z$ disjoint from that compact set. For every $j\ge k$, any smooth test function compactly supported in $B$ vanishes near each point of $\gamma(O_j)$ and satisfies $\TC{O_j}$. Thus \eqref{eq:EL2} implies that $H_{O_j}$ is harmonic on $B$. Its locally uniform limit $H$ is harmonic there as well. By Lemma~\ref{lem:dev}(i), $P_H$ is smooth near $H(z)$, so $f$ is smooth in a neighbourhood of $z$. Its Cauchy-Riemann equations hold off $K$ and hence, by continuity and density, throughout this neighbourhood. As $f$ is injective, it is conformal there. This proves $f\in\CH(L)$, so $L$ is non-removable.
\end{proof}

\begin{lemma}\label{lem:carrier}
For $\Gamma,F,U$ as in Theorem~\ref{thm:cantor}, there is a compact, totally disconnected, non-removable set $L\subset E(F)\cap U$.
\end{lemma}

\begin{proof}
Put $E=E(F)$. By M\"obius changes in the source and target we may assume that $\Gamma$ and $F(\Gamma)$ lie in $\C$. These changes preserve the singular set up to the change of source coordinates.

First suppose that $E\cap U$ contains no non-degenerate subarc. Fix $p\in E\cap U$. On each side of $p$ along $\Gamma$ there are points of $\Gamma\setminus E$ arbitrarily close to $p$. Choose two such points bounding a compact subarc $I\subset U$ about $p$ and put $L=E\cap I$. Then $L$ is compact and totally disconnected. The compact sets $L$ and $E\setminus\operatorname{int}_{\Gamma} I$ are disjoint, since neither endpoint lies in $E$. There is therefore an open neighbourhood $W$ of $L$ with $W\cap E=L$, which we may take small enough that $W$ and $F(W)$ lie in $\C$. If $L$ were removable, $F$ would be conformal on $W$ by \cite[Proposition~11]{Younsi16}, contrary to $p\in E$.

Now suppose that $E\cap U$ contains a non-degenerate compact subarc $A$. If $|A|>0$, remove a countable dense subset of $A$ and use inner regularity to choose a compact subset $L$ of the remainder of positive area. It contains no non-degenerate subarc, and is non-removable by Lemma~\ref{lem:elem}(b). If $|A|=0$, take a non-degenerate compact subarc $K$ in the relative interior of $A$ and an interior point $p$ of $K$. Choose an open neighbourhood $W\subset\C$ of $K$ with $W\cap\Gamma\subset A$ and $F(W)\subset\C$. Then $F|_W$ is conformal off $A$ and fails to be conformal in any neighbourhood of $p$. Lemma~\ref{lem:thin} gives the required set inside $K$.
\end{proof}

\subsection{Separating the image curves}

\begin{proof}[Proof of Theorem~\ref{thm:cantor}]
Fix $L$ from Lemma~\ref{lem:carrier}. By Lemma~\ref{lem:perfect}, $X=N(L)$ is a non-empty Polish space without isolated points. Since $L\subset\Gamma$, we have $X\subset N(\Gamma)$. For each $S\in\Stab(\Gamma)$ put
\[
R_S=\{(G_1,G_2)\in X^2:G_1=\nu(G_2\circ S)\}.
\]
The map $G_2\mapsto\nu(G_2\circ S)$ is continuous into $N(\Gamma)$, so $R_S$ is closed in $X^2$ even if $S$ does not preserve $L$. For fixed $G_2$ the section in the first variable contains at most one point. Hence $R_S$ has empty interior in $X^2$.

The curve $\Gamma$ is non-removable since $F$ is non-M\"obius. By Lemma~\ref{lem:stab} its stabiliser is at most countable. By \eqref{eq:orbit} any pair giving M\"obius-equivalent image curves lies in the union of the relations $R_S$. The following special case of Mycielski's construction \cite{Mycielski} avoids them all.

Let $\mathcal V$ be a neighbourhood of $\id$ in $\CH(L)$. Choose a non-empty relatively open set $W_{\emptyset}\subset X$ contained in $\mathcal V$, a compatible complete metric on $X$, and a sequence $R_1,R_2,\dots$ listing all the relations, with repetitions if necessary. At level $n\ge1$, choose two non-empty open subsets of each set of the previous level, indexed by extending the binary word of the parent by one digit. Require the closures in $X$ at level $n$ to be pairwise disjoint, contained in their respective parents and of diameter less than $2^{-n}$. For distinct words $s,t$ of length $n$ also require
\[
(\overline{W_s}\times\overline{W_t})\cap
\bigcup_{i=1}^n R_i=\emptyset.
\]
To make this choice, first choose one centre for each child in the product of the prescribed parent sets. For each ordered pair of distinct children the two-coordinate projection is open onto an open subset of $X^2$. The inverse image of each forbidden closed nowhere dense set, including the diagonal, is therefore nowhere dense in this product. We can avoid all these finitely many sets and then take sufficiently small open neighbourhoods of the chosen centres.

By completeness each infinite binary sequence specifies a unique point in the nested closures. The resulting map from $\{0,1\}^{\mathbb N}$ is continuous and injective, hence a homeomorphism onto a Cantor set $\mathcal C\subset\mathcal V\cap X$. Two distinct branches eventually belong to distinct sets at every subsequent level, so their points avoid each $R_i$ as a pair. Thus their images of $\Gamma$ are M\"obius-inequivalent. All these curves have the same welding by Lemma~\ref{lem:fibre}.
\end{proof}

\begin{remark}
The Cantor set in Theorem~\ref{thm:cantor} consists of homeomorphisms. The map $G\mapsto G(\Gamma)$ is continuous for the Hausdorff metric, and it is injective on $\mathcal C$. Its image is therefore a Cantor set of curves. No topological assertion about the quotient by M\"obius maps is needed. In particular, the argument does not produce a curve of positive area as asked for in \cite[Question~7 in the author's version]{BishopHard}.
\end{remark}

\section*{Declarations}

\textbf{Data and code availability.} The proofs in this article require no external datasets. The main results have been formalized in Lean~4 using Mathlib. The source code and instructions for reproducing the verification are available in the GitHub repository \url{https://github.com/renhu9120/conformal-welding-removability}.

\textbf{Use of generative AI.} The authors used OpenAI tools, including Codex, to search the literature, check mathematical arguments, and Lean formalization. The authors take full responsibility for the mathematical arguments, the formalization, and the final text.

\end{document}